\documentclass[a4paper,11pt,intlimits,oneside]{amsart}

\usepackage{enumerate, color}
\usepackage{amsfonts,amsmath}

\usepackage{latexsym,amssymb}

\usepackage{mathrsfs}
\usepackage{hyperref}

\allowdisplaybreaks

\newcommand{\comment}[1]{}

\newcommand{\bN}{{\mathbb N}}

\newcommand{\R}{{\mathbb R}}
\newcommand{\N}{{\mathbb N}}

\def\H{{\mathcal H}}

\newcommand{\ackname}{Acknowledgements}
\makeatletter
\if@titlepage
\newenvironment{acknowledgement}{%
	\titlepage
	\null\vfil
	\@beginparpenalty\@lowpenalty
	\begin{center}%
		\bfseries \ackname
		\@endparpenalty\@M
\end{center}}%
{\par\vfil\null\endtitlepage}
\else
\fi
\makeatother

\begin{document}
	
	\title[Hausdorff operators on $H_m^1(\mathbb R)$]{Sharp norm estimates for Hausdorff operators on the Hardy--Sobolev space $H_m^1(\mathbb R)$}         
	
	\author{Phung Gia Bao} 
	\address{Department of Education, Quy Nhon University, 170 An Duong Vuong, South Quy Nhon, Gia Lai, Vietnam} 
	\email{{\tt bao4651010002@st.qnu.edu.vn}}
	\author{Luong Dang Ky$^*$} 
	\address{Department of Education, Quy Nhon University, 170 An Duong Vuong, South Quy Nhon, Gia Lai, Vietnam} 
	\email{{\tt luongdangky@qnu.edu.vn}}
	\author{Nguyen Hoang Tuong Vy} 
	\address{Department of AI, FPT University, Quy Nhon AI Campus, East Quy Nhon, Gia Lai, Vietnam} 
	\email{{\tt vynht6@fe.edu.vn}}

	\thanks{$^*$Corresponding author}

\begin{abstract}
	Let $m\in \mathbb{N}_0$ and let $\varphi$ be a measurable function on
	$(0,\infty)$. We study the boundedness of the Hausdorff operator
	$\mathscr H_\varphi$ on the Hardy--Sobolev space $H_m^1(\mathbb R)$.
	For general $\varphi$, we establish two-sided estimates for the operator
	norm. When $\varphi\ge 0$, these estimates are sharp: we obtain a
	necessary and sufficient condition for boundedness and determine the
	exact operator norm,
	\[
	\|\mathscr H_\varphi\|_{H_m^1(\mathbb R)\to H_m^1(\mathbb R)}
	=
	\max_{k\in\{0,m\}}
	\int_0^\infty t^{-k}\varphi(t)\,dt.
	\]
\end{abstract}

	\maketitle
	\newtheorem{theorem}{Theorem}[section]
	\newtheorem{lemma}{Lemma}[section]
	\newtheorem{proposition}{Proposition}[section]
	\newtheorem{remark}{Remark}[section]
	\newtheorem{corollary}{Corollary}[section]
	\newtheorem{definition}{Definition}[section]
	\newtheorem{example}{Example}[section]
	\numberwithin{equation}{section}
	\newtheorem{Theorem}{Theorem}[section]
	\newtheorem{Lemma}{Lemma}[section]
	\newtheorem{Proposition}{Proposition}[section]
	\newtheorem{Remark}{Remark}[section]
	\newtheorem{Corollary}{Corollary}[section]
	\newtheorem{Definition}{Definition}[section]
	\newtheorem{Example}{Example}[section]
	\newtheorem*{theoremjj}{Theorem J-J}
	\newtheorem*{theorema}{Theorem A}
	\newtheorem*{theoremb}{Theorem B}
	\newtheorem*{theoremc}{Theorem C}
	\newtheorem*{conjecture}{Conjecture}
	\newtheorem*{open question}{Open question}

\section{Introduction and statement of the results}

Let $\varphi$ be a measurable function on $(0,\infty)$. The Hausdorff operator associated with $\varphi$ is defined, for suitable functions $f$, by
\begin{equation}\label{eq:def-Hausdorff-operator}
	\mathscr H_\varphi f(x):=\int_0^\infty\frac{\varphi(t)}{t} f\!\left(\frac{x}{t}\right)\,dt,\qquad x\in\mathbb R.
\end{equation}
The theory of Hausdorff summability dates back to Hausdorff's work \cite{Hau} in 1921. Hausdorff operators later emerged from this classical theory. The modern study of Hausdorff operators of the form \eqref{eq:def-Hausdorff-operator} began with the work of Liflyand and M\'oricz \cite{LM2000}, who studied their boundedness on the real Hardy space $H^1(\mathbb R)$. Hausdorff operators are closely related to many classical operators in analysis. Indeed, by choosing suitable kernel functions $\varphi$, one obtains as special cases the classical Hardy operator, its adjoint, Ces\`aro-type operators, Erd\'elyi--Kober fractional integral operators, de la Vall\'ee Poussin-type operators, Picard and Bessel operators, Stieltjes-type operators, and others. Moreover, the Riemann--Liouville and Weyl fractional integral operators can also be derived from Hausdorff operators. We refer the reader to the survey by Liflyand \cite{Li2013} and the recent comprehensive overview by Liflyand and Mirotin \cite{LM2024} for further details and related open problems.

One important direction of the theory concerns Hardy-type spaces. In \cite{HKQ18}, Hung, Ky and Quang determined the exact operator norm of $\mathscr H_\varphi$ on $H^1(\mathbb R)$. By passing to holomorphic Hardy spaces on the upper half-plane, the same authors \cite{HKQ20} established sharp boundedness results on holomorphic Hardy spaces $\mathcal H^p(\mathbb C_+)$. Recently, Hung and Ky \cite{HK25} extended these results to weighted Bergman and Hardy spaces, while Bellavita and Stylogiannis \cite{BS2026} characterized the spectrum of Hausdorff operators on weighted Bergman and power-weighted Hardy spaces. See also \cite{BG2024, GS} for boundedness and compactness results on Fock spaces. Another active line of research explores the interaction between Hausdorff operators and smoothness. Zhao and Guo \cite{ZG2019} established sharp necessary and sufficient conditions for boundedness on Sobolev spaces $W^{k,1}(\mathbb R^n)$, while Mirotin \cite{Mir2025} considered more general Hausdorff-type operators and obtained boundedness results on Sobolev spaces $W^{1,p}(\Omega)$. A natural space at the intersection of these two directions is the Hardy--Sobolev space $H_m^1(\mathbb R)$ introduced by Miyachi \cite{Miy}. These spaces combine the cancellation properties of Hardy spaces with higher-order Sobolev regularity by requiring the distributional derivatives up to order $m$ to belong to $H^1(\mathbb R)$. They therefore provide a natural setting for investigating how Hausdorff operators interact simultaneously with Hardy-space structure and higher-order smoothness. On the holomorphic side, a systematic Banach-range theory of Hardy--Sobolev spaces $\H^p_m(\mathbb C_+)$ on the upper half-plane has very recently been developed by Liang, Li and Qian \cite{LLQ}. Notably, their work includes an isometric boundary characterization identifying these spaces with a real-variable Hardy--Sobolev space on $\mathbb R$, which combines Hardy-space cancellation with Sobolev regularity, though in a way distinct from the space $H_m^1(\mathbb R)$ of Miyachi considered below. Their paper also establishes a Paley--Wiener theorem and gives applications to multiplication and composition operators.

To the best of our knowledge, Hausdorff operators on Hardy--Sobolev spaces have not been studied previously. In particular, it remains unclear whether the sharp boundedness criteria and exact norm formulas established on the classical Hardy space continue to hold in the presence of higher-order derivatives. For $m\geq1$, the presence of higher-order derivatives leads to substantial additional difficulties, since the action of the Hausdorff operator must be controlled simultaneously at the level of the function and its derivatives, while the relevant Hardy-space structure has to be preserved under differentiation. These difficulties are absent in the case $m=0$ and require new arguments beyond those used for the classical Hardy space. The aim of the present paper is to address this problem by establishing sharp two-sided estimates for Hausdorff operators on Hardy--Sobolev spaces $H_m^1(\mathbb R)$. More precisely, for arbitrary measurable kernels $\varphi$, we establish two-sided estimates for the operator norm of $\mathscr H_\varphi$ on $H_m^1(\mathbb R)$. When $\varphi$ is nonnegative, these estimates become sharp and yield the exact operator norm. The proofs combine real-variable Hardy space techniques with complex-analytic methods on the upper half-plane, where boundary values and higher-order derivatives interact in an essential way.

Let $\mathcal S(\R)$ denote the Schwartz space. Let $\Phi\in\mathcal S(\R)$ satisfy $\int_{\R}\Phi(x)\,dx\neq0$, and define
\[\Phi_t(x):=t^{-1}\Phi(x/t),\qquad t>0.\]
Following Fefferman and Stein \cite{FS}, the Hardy space $H^1(\R)$ is defined by
\[H^1(\R):=\left\{f\in\mathcal S'(\R): M_\Phi f\in L^1(\R)\right\},\]
where $M_\Phi f(x):= \sup_{t>0}|f*\Phi_t(x)|$, with the norm
\[\|f\|_{H^1(\R)}:=\|M_\Phi f\|_{L^1(\R)}<\infty.\]
Following Miyachi \cite{Miy}, for $m\in\N_0:=\{0,1,2,\ldots\}$, the
Hardy--Sobolev space $H_m^1(\R)$ is defined by
\[H_m^1(\R):=\left\{f\in\mathcal S'(\R):\text{the distributional derivative }
f^{(k)}\in H^1(\R)\text{ for all } k=0,\ldots,m\right\},\]
with the norm 
\[\|f\|_{H_m^1(\R)}:=\sum_{k=0}^{m}\|f^{(k)}\|_{H^1(\R)}<\infty.\]

Let  $m \in \bN_0$ and let $\varphi$ be a measurable function on $(0,\infty)$, which may or may not satisfy
\begin{equation}\label{Bm1}
	\max_{k\in\{0,m\}}
	\int_0^\infty t^{-k}|\varphi(t)|\,dt<\infty.
\end{equation}
As will be shown in Lemma~\ref{lem:Hausdorff-basic}\eqref{lem:Hausdorff-basic-max},
\[
\max_{k\in\{0,m\}}
\int_0^\infty t^{-k}|\varphi(t)|\,dt
=
\max_{k\in\{0,\ldots,m\}}
\int_0^\infty t^{-k}|\varphi(t)|\,dt.
\]

Our main result reads as follows.

\begin{theorem}\label{thm:main}
	Let $m \in \bN_0$ and let $\varphi$ be a measurable function on $(0,\infty)$. Then:
	\begin{enumerate}[\rm (i)]
		\item\label{thm:main-1} If \eqref{Bm1} holds, then $\mathscr H_\varphi$ is bounded on $H_m^1(\R)$. Moreover,
		$$\max_{k\in\{0,m\}} \left|\int_0^\infty t^{- k}\varphi(t)\, dt\right| \le \|\mathscr H_\varphi\|_{H_m^1(\R) \to H_m^1(\R)} \le \max_{k\in\{0,m\}} \int_0^\infty t^{- k} |\varphi(t)| dt.$$
		
		\item\label{thm:main-2} Conversely, if $\varphi \ge 0$ and $\mathscr H_\varphi$ is bounded on $H_m^1(\R)$, then \eqref{Bm1} holds. Moreover,
		\[\|\mathscr H_\varphi\|_{H_m^1(\R) \to H_m^1(\R)} = \max_{k\in\{0,m\}} \int_0^\infty t^{- k}\varphi(t)\, dt.\]
	\end{enumerate}
\end{theorem}

\begin{corollary}
	Let $m\in\bN_0$ and let $\varphi$ be a nonnegative measurable function on $(0,\infty)$. Then $\mathscr H_\varphi$ is bounded on $H_m^1(\R)$ if and only if \eqref{Bm1} holds. In this case,
	\[
	\|\mathscr H_\varphi\|_{H_m^1(\R)\to H_m^1(\R)}
	=
	\max_{k\in\{0,m\}}
	\int_0^\infty t^{-k}\varphi(t)\,dt.
	\]
\end{corollary}

\begin{remark}
	\begin{enumerate}[\rm (i)]
		\item
		Although the norms on $H^1(\mathbb R)$ and $H_m^1(\mathbb R)$ depend on the choice of $\Phi$, the operator norm estimates in Theorem~\ref{thm:main}, including the exact norm formula in
		part~\eqref{thm:main-2}, are independent of~$\Phi$.
		
		\item In fact, the proof of the lower bound in Theorem~\ref{thm:main}\eqref{thm:main-1} does not rely on the particular norm on $H^1(\mathbb R)$ used here. Consequently, the same lower bound remains valid for any norm on $H_m^1(\mathbb R)$ induced by any equivalent norm on $H^1(\mathbb R)$. See Remark~\ref{re:norm-independent-lower-bound}.
	\end{enumerate}
\end{remark}

The organization of the paper is as follows. Section~2 is devoted to auxiliary results on holomorphic Hardy and Hardy--Sobolev spaces on the upper half-plane, which play a key role in the proof of Theorem~\ref{thm:main}. The proof of Theorem~\ref{thm:main} is given in Section~3.

Throughout the paper, the notation $A\lesssim B$ means that $A\le CB$ for some positive constant $C$ independent of the relevant parameters. The value of $C$ may vary from line to line. We write $A\gtrsim B$ if $B\lesssim A$, and $A\sim B$ if both $A\lesssim B$ and $B\lesssim A$ hold.

\section{Auxiliary results}

Let
\[
\mathbb C_+:=\{x+iy\in\mathbb C:y>0\}
\]
denote the upper half-plane. For $0<p<\infty$, the Hardy space $\H^p(\mathbb C_+)$ is defined as the set of all holomorphic functions $f$ on $\mathbb C_+$ such that
\[
\|f\|_{\H^p(\mathbb C_+)}
:=
\sup_{y>0}
\left(
\int_{\mathbb R}
|f(x+iy)|^p\,dx
\right)^{1/p}
<\infty.
\]
Following \cite{LLQ}, for $m\in\N_0$, the Hardy--Sobolev space $\H_m^p(\mathbb C_+)$ is defined as the set of all holomorphic functions $f$ on $\mathbb C_+$ such that
\begin{equation}
	\|f\|_{\H_m^p(\mathbb C_+)}
	:=
	\sum_{k=0}^{m}
	\|f^{(k)}\|_{\H^p(\mathbb C_+)}<\infty.
\end{equation}

\begin{remark}\label{re:boundary-values}
	It is well known (see, e.g., \cite[Chapter 11]{Du}) that every function \(f\in\H^1(\mathbb{C}_+)\) admits a boundary value function
	\begin{equation}
		f^*(x)
		=
		\lim_{y\to 0^+}f(x+iy)
		\quad\text{for a.e. }x\in\mathbb{R},
	\end{equation}
	which belongs to \(H^1(\mathbb{R})\). Moreover, 
	\[\|f^*\|_{H^1(\R)}\sim \|f\|_{\H^1(\mathbb C_+)}=\|f^*\|_{L^1(\R)},\]
	where the implicit constants are independent of $f$. Consequently, by \cite[Theorem 3.1]{LLQ}, if $f\in\H^1_m(\mathbb C_+)$, then $f^*\in H^1_m(\mathbb{R})$, and
	\[(f^{(k)})^*= (f^*)^{(k)},\quad k=0,\ldots,m,\]
	so that
	\[\|f^*\|_{H^1_m(\R)}\sim \|f\|_{\H^1_m(\mathbb C_+)}.\]
\end{remark}

The following two lemmas play a crucial role in the proof of Theorem~\ref{thm:main}.

\begin{lemma}\label{lem:hardy-boundary-integral}
	For every $f\in\H^1(\mathbb C_+)$, we have
	\[
	\int_0^\infty |f(iy)|\,dy
	\le
	\frac12\,\|f\|_{\H^1(\mathbb C_+)}.
	\]
\end{lemma}

\begin{proof}
	By the Riesz factorization theorem (see, e.g., \cite[Theorem 2.3]{Gar}), we may write
	\[
	f=B\,g,
	\]
	where $B$ is the Blaschke product associated with the zeros of $f$, and
	$g\in\H^1(\mathbb C_+)$ is zero-free in $\mathbb C_+$. Moreover,
	\[
	|B^*(x)|=1 \quad\text{for almost every }x\in\mathbb R,
	\qquad
	\|g\|_{\H^1(\mathbb C_+)}
	=
	\|f\|_{\H^1(\mathbb C_+)}.
	\]
	
	Since $g$ is zero-free in $\mathbb C_+$, it admits an analytic square root. Define
	\[
	f_1:=Bg^{1/2},
	\qquad
	f_2:=g^{1/2}.
	\]
	Then
	\begin{equation}\label{eq:factorization-norm}
		f=f_1f_2,
		\qquad
		\|f_1\|_{\H^2(\mathbb C_+)}^2
		=
		\|f_2\|_{\H^2(\mathbb C_+)}^2
		=
		\|f\|_{\H^1(\mathbb C_+)}.
	\end{equation}	
	Since $f_1,f_2\in\H^2(\mathbb C_+)$, the classical Paley--Wiener theorem (see, e.g., \cite[Theorem 19.2]{Ru}) yields the existence of functions \(h_1,h_2\in L^2(0,\infty)\) satisfying
	\begin{equation}\label{eq:paley-wiener-isometry}
		f_k(z)
		=
		\int_0^\infty h_k(t)e^{itz}\,dt,
		\qquad
		\|h_k\|_{L^2(0,\infty)}
		=
		\frac{1}{\sqrt{2\pi}}
		\|f_k\|_{\H^2(\mathbb C_+)},
		\quad
		k=1,2.
	\end{equation}
	
	Using \eqref{eq:factorization-norm}, \eqref{eq:paley-wiener-isometry}, Tonelli's theorem, and Hilbert's integral inequality, we obtain
	\begin{align*}
		\int_0^\infty |f(iy)|\,dy
		=
		\int_0^\infty |f_1(iy)f_2(iy)|\,dy
		&\le
		\int_0^\infty
		\int_0^\infty
		\int_0^\infty
		|h_1(t)||h_2(s)|
		e^{-y(t+s)}
		\,dt\,ds\,dy\\
		&=
		\int_0^\infty
		\int_0^\infty
		\frac{|h_1(t)||h_2(s)|}{t+s}
		\,dt\,ds\\
		&\le
		\pi
		\|h_1\|_{L^2(0,\infty)}
		\|h_2\|_{L^2(0,\infty)}=
		\frac12
		\|f\|_{\H^1(\mathbb C_+)}.
	\end{align*}
\end{proof}

\begin{lemma}\label{lem:mth-derivative-approximation}
	Let $m\in\mathbb{N}_0$, $\varepsilon\in(0,1)$, and
	\[
	f_{\varepsilon}(z) = (z+i)^{-(1+\varepsilon)}, \qquad z\in\mathbb{C}_{+}.
	\]
	For each $\sigma\in(0,1)$, define
	\[
	F_{\varepsilon,\sigma}(z) = C_{\varepsilon,m}\, (z+i)^{m-1-\varepsilon}\, (1-i\sigma z)^{-m},\qquad z\in\mathbb{C}_{+},
	\]
	where
	\[
	C_{\varepsilon,m}:=
	\begin{cases}
		\displaystyle\Biggl(\prod_{j=1}^{m}(j-1-\varepsilon)\Biggr)^{-1} & \text{if } m\geq 1,\\[1mm]
		1 & \text{if } m=0.
	\end{cases}
	\]
	Then $f_{\varepsilon},\, F_{\varepsilon,\sigma}\in \H_{m}^{1}(\mathbb{C}_{+})$, and
	\[
	\lim_{\sigma\to 0}
	\bigl\|F_{\varepsilon,\sigma}^{(m)}-f_{\varepsilon}\bigr\|_{\H^{1}(\mathbb{C}_{+})}
	=0.
	\]
\end{lemma}

\begin{proof}
	For every \(0\le k\le m\), the derivative \(f_{\varepsilon}^{(k)}\) is a scalar multiple of \((z+i)^{-1-\varepsilon-k}\), while \(F_{\varepsilon,\sigma}^{(k)}\) is a finite linear combination of terms of the form
	\[
	\sigma^\ell (z+i)^{m-1-\varepsilon-j}(1-i\sigma z)^{-(m+\ell)},
	\qquad j,\ell\ge 0,\ \ j+\ell=k.
	\]
	Using the bounds
	\[
	|z+i|\ge (x^{2}+1)^{1/2}
	\quad\text{and}\quad
	|1-i\sigma z|\ge \max\{\sigma|z+i|,1\},
	\]
	which hold for \(z=x+iy\in\mathbb{C}_{+}\) and \(0<\sigma<1\), we obtain
	\[
	\bigl|f_{\varepsilon}^{(k)}(z)\bigr|,
	\ \bigl|F_{\varepsilon,\sigma}^{(k)}(z)\bigr|
	\lesssim (x^{2}+1)^{-(1+\varepsilon)/2},
	\qquad z=x+iy\in\mathbb{C}_{+},\quad 0\le k\le m,
	\]
	where the implicit constants are independent of \(y>0\). Consequently, since \(1+\varepsilon>1\),
	\[
	\sup_{y>0}\|f_{\varepsilon}^{(k)}(\cdot+iy)\|_{L^{1}(\mathbb{R})}<\infty
	\quad\text{and}\quad
	\sup_{y>0}\|F_{\varepsilon,\sigma}^{(k)}(\cdot+iy)\|_{L^{1}(\mathbb{R})}<\infty.
	\]
	Thus \(f_{\varepsilon},F_{\varepsilon,\sigma}\in \H_{m}^{1}(\mathbb{C}_{+})\).	
	
	It remains to prove that
	\begin{equation}\label{eq:mth-derivative-approximation}
		\lim_{\sigma\to 0}
		\bigl\|F_{\varepsilon,\sigma}^{(m)}-f_{\varepsilon}\bigr\|_{\H^{1}(\mathbb{C}_{+})}
		=0.
	\end{equation}

	The case $m=0$ is trivial, since $F_{\varepsilon,\sigma}^{(0)}=f_\varepsilon$. When $m\geq 1$, Leibniz's rule yields
	$$F_{\varepsilon,\sigma}^{(m)}(z) - f_\varepsilon(z) = f_\varepsilon(z)\big((1-i\sigma z)^{-m}-1\big) + \sum_{k=1}^m C_k (z+i)^{k-1-\varepsilon} \sigma^k (1-i\sigma z)^{-(m+k)},$$	
	where the constants 
	\[C_k := \binom{m}{k} i^k \frac{(m+k-1)!}{(m-1)!} \left( \prod_{j=1}^k (j-1-\varepsilon) \right)^{-1}\]
	are independent of $z$ and $\sigma$. This implies that, for every $x\in\R$,
	\begin{align*}
		&\quad\lim\limits_{\sigma\to 0} (F_{\varepsilon,\sigma}^{(m)}-f_\varepsilon)^*(x)\\
		&=\lim\limits_{\sigma\to 0} \left[(x+i)^{-(1+\varepsilon)} \big((1-i\sigma x)^{-m}-1\big) +\sum_{k=1}^m C_k (x+i)^{k-1-\varepsilon} \sigma^k (1-i\sigma x)^{-(m+k)}\right]=0
	\end{align*}
	and, using the estimate $|1-i\sigma x|\geq \max\{\sigma |x+i|,1\}$ valid for every $0<\sigma<1$,
	\begin{align*}
		\left|(F_{\varepsilon,\sigma}^{(m)}-f_\varepsilon)^*(x)\right|&\le		|x+i|^{-(1+\varepsilon)} \big(|1-i\sigma x|^{-m}+1\big)+\\
		&\quad	+\sum_{k=1}^{m}
		|C_k|
		|x+i|^{k-1-\varepsilon}
		\left(\frac{\sigma}{|1-i\sigma x|}\right)^k
		|1-i\sigma x|^{-m}\\
		&\leq \left(2 + \sum_{k=1}^{m} |C_k|\right) |x+i|^{-(1+\varepsilon)}= \left(2 + \sum_{k=1}^{m} |C_k|\right) \frac{1}{(x^2+1)^{(1+\varepsilon)/2}}.
	\end{align*}
	Therefore, by Remark \ref{re:boundary-values} and the dominated convergence theorem,
	\[\lim\limits_{\sigma\to 0} \|F_{\varepsilon,\sigma}^{(m)}-f_\varepsilon\|_{\H^1(\mathbb C_+)}=\lim\limits_{\sigma\to 0} \|(F_{\varepsilon,\sigma}^{(m)}-f_\varepsilon)^*\|_{L^1(\mathbb R)}=0.\]
	This proves \eqref{eq:mth-derivative-approximation}, and thus completes the proof of Lemma \ref{lem:mth-derivative-approximation}.

\end{proof}

\section{Proof of Theorem \ref{thm:main}}

We begin with the following basic lemma.

\begin{lemma}\label{lem:Hausdorff-basic}
	Let $m\in\N_0$ and let $\varphi$ be a measurable function on $(0,\infty)$ satisfying \eqref{Bm1}. Then the following statements hold:
	\begin{enumerate}[\rm (i)]
		\item\label{lem:Hausdorff-basic-max} We have
		\[
		\max_{k\in\{0,\ldots,m\}}
		\int_0^\infty
		t^{-k}
		|\varphi(t)|\,dt
		=
		\max_{k\in\{0,m\}}
		\int_0^\infty
		t^{-k}
		|\varphi(t)|\,dt.
		\]
		
		\item\label{lem:Hausdorff-basic-derivative} For every $f\in H^1_m(\R)$ and every $k=0,\ldots,m$, 
		\[\left(\mathscr H_\varphi f\right)^{(k)}=\int_{0}^{\infty}\frac{\varphi(t)}{t^{1+k}}
		f^{(k)}\!\left(\frac{\cdot}{t}\right)\,dt=: \mathscr H_{\varphi_k}(f^{(k)})\]
		in the sense of distributions, where
		\[\varphi_k(t):=\frac{\varphi(t)}{t^k}.\]
		
		\item\label{lem:Hausdorff-basic-bounded} The Hausdorff operator $\mathscr H_\varphi$ is bounded on $H_m^1(\R)$, moreover,
		\[\|\mathscr H_\varphi\|_{H_m^1(\R) \to H_m^1(\R)} \le \max_{k\in\{0, m\}} \int_0^\infty t^{- k} |\varphi(t)| dt.\]
	
	\end{enumerate}
\end{lemma}

\begin{proof}
	
	\eqref{lem:Hausdorff-basic-max} The case $m=0$ is trivial. For $m\ge1$ and $0\le k\le m$, Hölder's inequality yields
	\[
	\int_0^\infty t^{-k}|\varphi(t)|\,dt
	\le
	\left(\int_0^\infty |\varphi(t)|\,dt\right)^{1-k/m}
	\left(\int_0^\infty t^{-m}|\varphi(t)|\,dt\right)^{k/m}\leq \max_{j\in\{0,m\}}
	\int_0^\infty
	t^{-j}
	|\varphi(t)|\,dt.
	\]
	Consequently,
	\[
	\max_{k\in\{0,\ldots,m\}}
	\int_0^\infty
	t^{-k}
	|\varphi(t)|\,dt
	=
	\max_{k\in\{0,m\}}
	\int_0^\infty
	t^{-k}
	|\varphi(t)|\,dt.
	\]
	
	\eqref{lem:Hausdorff-basic-derivative} 	
	The case $m=0$ is trivial, so assume that $m\ge1$. Since $\varphi_{k+1}(t)=\frac{\varphi_k(t)}{t}$, an induction on $k$ reduces the proof to establishing
	\begin{equation}\label{eq:Hausdorff-derivative}
		\left(\mathscr H_\varphi f\right)'
		=
		\mathscr H_{\varphi_1}(f')
		=
		\int_0^\infty
		\frac{\varphi(t)}{t^2}
		f'\!\left(\frac{\cdot}{t}\right)\,dt
	\end{equation}
	in the sense of distributions. Indeed, for every $\phi\in \mathcal S(\R)$, by Tonelli's theorem, we have
	\[\int_{\R}\int_{0}^{\infty} \frac{|\varphi(t)|}{t} \left|f\left(\frac{x}{t}\right)\right| |\phi'(x)| \,dx\, dt\leq \|\phi'\|_{L^\infty(\R)} \|f\|_{L^1(\R)} \int_{0}^{\infty} |\varphi(t)|\, dt<\infty\]
	and
	\[\int_{\R}\int_{0}^{\infty} \frac{|\varphi(t)|}{t^2} \left|f'\left(\frac{x}{t}\right)\right| |\phi(x)| \,dx\, dt\leq \|\phi\|_{L^\infty(\R)} \|f'\|_{L^1(\R)} \int_{0}^{\infty} t^{-1} |\varphi(t)|\, dt<\infty.\]
	Hence, by Fubini's theorem,
	\begin{align*}
		\int_{\R} \mathscr H_\varphi f(x) \phi'(x) dx = \int_{-\infty}^\infty \left(\int_0^\infty \frac{\varphi(t)}{t} f\left(\frac{x}{t}\right) dt \right)  \phi'(x) dx
		&= \int_0^\infty \frac{\varphi(t)}{t} \left(\int_{\R} f\left(\frac{x}{t}\right) \phi'(x) dx\right) dt\\
		&=  \int_0^\infty \frac{\varphi(t)}{t} \left(-\int_{\R} \frac{1}{t}  f'\left(\frac{x}{t}\right) \phi(x) dx\right) dt\\
		&= - \int_{-\infty}^\infty \left(\int_0^\infty \frac{\varphi(t)}{t^2} f'\left(\frac{x}{t}\right) dt \right) \phi(x) dx.
	\end{align*}
	This proves that \eqref{eq:Hausdorff-derivative} holds in the sense of distributions.
	
	\eqref{lem:Hausdorff-basic-bounded} For every $f\in H_m^1(\R)$, by \cite[Theorem~1]{Ky22}, \eqref{lem:Hausdorff-basic-max}, and \eqref{lem:Hausdorff-basic-derivative}, we obtain
	\begin{align*}
		\|\mathscr H_\varphi f\|_{H^1_m(\R)}= \sum_{k=0}^{m} \|(\mathscr H_\varphi f)^{(k)}\|_{H^1(\R)}&\leq \sum_{k=0}^{m} \int_0^\infty t^{-k} |\varphi(t)|\,dt \|f^{(k)}\|_{H^1(\R)}\\
		&\leq \max_{0\le k\le m}
		\int_0^\infty
		t^{-k}
		|\varphi(t)|\,dt \,\sum_{k=0}^{m} \|f^{(k)}\|_{H^1(\R)}\\
		&= \max_{k\in\{0,m\}} \int_0^\infty t^{-k} |\varphi(t)|\,dt\, \|f\|_{H^1_m(\R)}.
	\end{align*}
	This proves that $\mathscr H_\varphi$ is bounded on $H_m^1(\R)$, moreover,
	\begin{equation}\label{eq:bound-Hphi-Hm1}
		\|\mathscr H_\varphi\|_{H_m^1(\R) \to H_m^1(\R)} \le \max_{k\in\{0, m\}} \int_0^\infty t^{- k} |\varphi(t)| \,dt.
	\end{equation}

\end{proof}

We are now in a position to prove Theorem~\ref{thm:main}.

\begin{proof}[Proof of Theorem \ref{thm:main}]
	
	\eqref{thm:main-1} By Lemma \ref{lem:Hausdorff-basic}\eqref{lem:Hausdorff-basic-bounded}, it suffices to prove that
	\begin{equation}\label{eq:operator-norm-lower-bound}
		\max_{k\in\{0,m\}} \left|\int_0^\infty t^{- k} \varphi(t) \,dt\right|\leq \|\mathscr H_\varphi\|_{H_m^1(\R) \to H_m^1(\R)}.
	\end{equation}

	Let $\varepsilon,\sigma\in(0,1)$ be arbitrary, and let
	\[
	f_{\varepsilon}(z) = (z+i)^{-(1+\varepsilon)}, \qquad z\in\mathbb{C}_{+}.
	\]
	and
	\[
	F_{\varepsilon,\sigma}(z) = C_{\varepsilon,m}\, (z+i)^{m-1-\varepsilon}\, (1-i\sigma z)^{-m},\qquad z\in\mathbb{C}_{+},
	\]
	be as in Lemma \ref{lem:mth-derivative-approximation}. Then, by Remark~\ref{re:boundary-values} and Lemma~\ref{lem:mth-derivative-approximation},
	\begin{equation}\label{eq:real-mth-derivative-approximation}
		0\leq \left\|\big(F_{\varepsilon,\sigma}^*\big)^{(m)} - f_\varepsilon^*\right\|_{H^1(\R)} \lesssim \|F_{\varepsilon,\sigma}^{(m)} - f_\varepsilon\|_{\mathcal H^1(\mathbb C_+)}\xrightarrow{\sigma\to 0} 0,
	\end{equation}
	where the implicit constant in $\lesssim$ is independent of $\varepsilon$ and $\sigma$.
	
	Let $\delta\in(0,1)$ be arbitrary, and define
	\[
	\varphi_\delta(t)
	:=
	\varphi(t)\chi_{(\delta,1/\delta)}(t),
	\qquad t>0.
	\]
	Then, by Lemma~\ref{lem:Hausdorff-basic}\eqref{lem:Hausdorff-basic-bounded}, we see that
	\begin{align}\label{eq:Hausdorff-truncation-estimate}
		\|\mathscr H_\varphi-\mathscr H_{\varphi_\delta}\|_{H_m^1(\R)\to H_m^1(\R)}
		&\le
		\max_{k\in\{0, m\}}
		\int_0^\infty
		t^{-k}
		|\varphi(t)-\varphi_\delta(t)|
		\,dt
		\nonumber\\
		&=
		\max_{k\in\{0, m\}}
		\left(
		\int_0^\delta t^{-k}|\varphi(t)|\,dt
		+
		\int_{1/\delta}^\infty t^{-k}|\varphi(t)|\,dt
		\right),
	\end{align}
	moreover, by \eqref{eq:real-mth-derivative-approximation},	
	\begin{align}\label{eq:Hausdorff-real-mth-derivative-approximation}
		0&\leq\left\|\int_{0}^{\infty} \frac{t^{-m}\varphi_\delta(t)}{t} \big(F_{\varepsilon,\sigma}^*\big)^{(m)}\Big(\frac{\cdot}{t}\Big)\, dt - \int_{0}^{\infty} \frac{t^{-m}\varphi_\delta(t)}{t} f_\varepsilon^*\Big(\frac{\cdot}{t}\Big) \,dt\right\|_{H^1(\R)}\nonumber\\
		&\leq \left\|\big(F_{\varepsilon,\sigma}^*\big)^{(m)} - f_\varepsilon^*\right\|_{H^1(\R)} \int_{0}^{\infty} |t^{-m} \varphi_\delta(t)|\,dt\nonumber\\
		&\leq \left\|\big(F_{\varepsilon,\sigma}^*\big)^{(m)} - f_\varepsilon^*\right\|_{H^1(\R)} \int_{0}^{\infty} t^{-m} |\varphi(t)|\,dt \xrightarrow{\sigma\to 0} 0.
	\end{align}

	For each $x\in\R$, define
	\[\phi_{\varepsilon, x}(t) := \frac{t^\varepsilon}{(x + it)^{1 + \varepsilon}},\qquad t>0.\]
	Using the mean value theorem, 
	\begin{align}\label{eq:Hausdorff-error}
		\left|\mathscr H_{\varphi_\delta}\big(f_\varepsilon^*\big)(x) - f_\varepsilon^*(x)\int_0^\infty \varphi_\delta(t) \,dt\right|
		&= \left|\int_0^\infty \frac{\varphi_\delta(t)}{t} \frac{1}{\left(\frac{x}{t} + i\right)^{1 + \varepsilon}}  dt - \frac{1}{\left(x + i\right)^{1 + \varepsilon}} \int_0^\infty  \varphi_\delta(t) dt\right|\nonumber\\
		&\leq \int_\delta^{1/\delta}\left|\phi_{\varepsilon, x}(t) - \phi_{\varepsilon, x}(1)\right| |\varphi(t)| \,dt\nonumber\\
		&\leq \int_\delta^{1/\delta} \left(|t-1| \sup_{\delta<s<1/\delta}|\phi'_{\varepsilon, x}(s)|\right) |\varphi(t)| \,dt\nonumber\\
		&\leq \int_\delta^{1/\delta} (\delta^{-1} - 1)\left(\frac{\varepsilon \delta^{\varepsilon - 1}}{|x + i\delta|^{1 + \varepsilon}} + \frac{(1 + \varepsilon)\delta^{-\varepsilon}}{|x + i\delta|^{2+ \varepsilon}}\right)|\varphi(t)| \,dt\nonumber\\
		&\leq \left(\frac{\varepsilon \delta^{-3}}{|x + i|^{1 + \varepsilon}} + \frac{2\delta^{-5}}{|x + i|^{2}}\right)\int_\delta^{1/\delta} |\varphi(t)| \,dt,
	\end{align}
	where we used $\delta^{-1}-1\le\delta^{-1}$, $|x+i\delta|\ge\delta|x+i|$, $1+\varepsilon\le2$,
	$\delta^{-3-2\varepsilon}\le\delta^{-5}$, and $|x+i|\ge1$. By a similar argument, with $t^{-m}\varphi_\delta(t)$ in place of $\varphi_\delta(t)$, we obtain
	\begin{align}\label{eq:Hausdorff-error-mth-derivative}
		0&\leq\left|\int_{0}^{\infty} \frac{t^{-m}\varphi_\delta(t)}{t}\, f_\varepsilon^*\left(\frac{x}{t}\right)\,dt - f_\varepsilon^*(x) \int_{0}^{\infty} t^{-m}\,\varphi_\delta(t)\,dt\right|\nonumber\\
		&\leq \left(\frac{\varepsilon \delta^{-3}}{|x + i|^{1 + \varepsilon}} + \frac{2\delta^{-5}}{|x + i|^{2}}\right)\int_\delta^{1/\delta} t^{-m}|\varphi(t)| \,dt.
	\end{align}
	
	For each $a>0$, let $D_a$ denote the dilation operator defined by
	$D_ag(x):=g(ax)$. Since $\|D_ag\|_{H^1(\R)}=a^{-1}\|g\|_{H^1(\R)}$,
	Lemma \ref{lem:Hausdorff-basic}\eqref{lem:Hausdorff-basic-derivative}
	yields, for every $k=0,\ldots,m$,
	\begin{align*}
		0&\leq\left\|\left(\mathscr H_{\varphi_\delta}\big( D_a(f_\varepsilon^*)\big) - D_a(f_\varepsilon^*)\int_{0}^{\infty} \varphi_\delta(t)\,dt\right)^{(k)}\right\|_{H^1(\R)}\\
		&= a^{k-1} \left\|\int_{0}^{\infty} \frac{\varphi_\delta(t)}{t^{1+k}} (f_\varepsilon^*)^{(k)}\left(\frac{\cdot}{t}\right)\,dt - (f_\varepsilon^*)^{(k)}\int_{0}^{\infty} \varphi_\delta(t)\,dt\right\|_{H^1(\R)}
	\end{align*}
	and
	\[\left\|\left(D_a(f_\varepsilon^*)\right)^{(k)}\right\|_{H^1(\R)}=a^{k-1}\left\|(f_\varepsilon^*)^{(k)}\right\|_{H^1(\R)}.\]
	Since both the numerator and the denominator are finite sums of the form
	$\sum_{k=0}^{m}a^{k-1}c_k$, the common factor $a^{-1}$ cancels in the ratio, and letting $a\to0$ picks out the $k=0$ term in each sum. This, together with \eqref{eq:Hausdorff-error}, implies that
	\begin{align*}
		0&\leq\frac{\left\|\mathscr H_{\varphi_\delta}\big( D_a(f_\varepsilon^*)\big) - D_a(f_\varepsilon^*)\int_{0}^{\infty} \varphi_\delta(t)\,dt\right\|_{H^1_m(\R)}}{\left\|D_a(f_\varepsilon^*)\right\|_{H^1_m(\R)}}\\
		&\xrightarrow{a\to 0} \frac{\left\|\mathscr H_{\varphi_\delta}(f_\varepsilon^*) - f_\varepsilon^*\int_{0}^{\infty} \varphi_\delta(t)\,dt\right\|_{H^1(\R)}}{\|f_\varepsilon^*\|_{H^1(\R)}}\\
		&\lesssim \frac{\left\|\mathscr H_{\varphi_\delta}(f_\varepsilon^*) - f_\varepsilon^*\int_{0}^{\infty} \varphi_\delta(t)\,dt\right\|_{L^1(\R)}}{\|f_\varepsilon^*\|_{L^1(\R)}}\\
		&\leq \int_\delta^{1/\delta} |\varphi(t)| \,dt\frac{\int_{\R} \left(\frac{\varepsilon \delta^{-3}}{|x + i|^{1 + \varepsilon}} + \frac{2\delta^{-5}}{|x + i|^{2}}\right)dx}{\int_{\R} \frac{1}{|x + i|^{1 + \varepsilon}}dx}\xrightarrow{\varepsilon\to 0} 0,
	\end{align*}
	where the estimate $\lesssim$ follows from Remark~\ref{re:boundary-values} and \cite[Theorem~1.1]{HKQ20}, with an implicit constant independent of $\varepsilon$ and $\delta$. Therefore, a standard functional-analytic argument yields
	\[\left|\int_{\delta}^{1/\delta} \varphi(t)\,dt\right|=\left|\int_{0}^{\infty} \varphi_\delta(t)\,dt\right|\leq \|\mathscr H_{\varphi_\delta}\|_{H_m^1(\R)\to H_m^1(\R)}.\]
	Combining this with \eqref{eq:Hausdorff-truncation-estimate} and $\max_{k\in\{0,m\}} \int_{0}^{\infty} t^{-k} |\varphi(t)|\,dt<\infty$, we obtain
	\begin{align}\label{eq:lower-bound-k=0}
		\|\mathscr H_{\varphi}\|_{H_m^1(\R)\to H_m^1(\R)}&\geq \|\mathscr H_{\varphi_\delta}\|_{H_m^1(\R)\to H_m^1(\R)} - \|\mathscr H_\varphi -\mathscr H_{\varphi_\delta}\|_{H_m^1(\R)\to H_m^1(\R)}\nonumber\\
		&\geq \left|\int_{0}^{\infty} \varphi(t)\,dt\right| - 2 \max_{k\in\{0, m\}}
		\left(
		\int_0^\delta t^{-k}|\varphi(t)|\,dt
		+
		\int_{1/\delta}^\infty t^{-k}|\varphi(t)|\,dt
		\right)\nonumber\\
		&\xrightarrow{\delta\to 0} \left|\int_{0}^{\infty} \varphi(t)\,dt\right|.
	\end{align}

	Following the same line of argument, for every $k=0,\ldots,m$, we obtain
	\begin{align*}
		0&\leq \left\|\left(\mathscr H_{\varphi_\delta}\big( D_a(F_{\varepsilon,\sigma}^*)\big) - D_a(F_{\varepsilon,\sigma}^*)\int_{0}^{\infty} t^{-m}\,\varphi_\delta(t)\,dt\right)^{(k)}\right\|_{H^1(\R)}\\
		&= a^{k-1} \left\|\int_{0}^{\infty} \frac{\varphi_\delta(t)}{t^{1+k}}\, (F_{\varepsilon,\sigma}^*)^{(k)}\left(\frac{\cdot}{t}\right)\,dt - (F_{\varepsilon,\sigma}^*)^{(k)}\int_{0}^{\infty} t^{-m}\,\varphi_\delta(t)\,dt\right\|_{H^1(\R)}
	\end{align*}
	and
	\[\left\|\left(D_a(F_{\varepsilon,\sigma}^*)\right)^{(k)}\right\|_{H^1(\R)}=a^{k-1}\left\|(F_{\varepsilon,\sigma}^*)^{(k)}\right\|_{H^1(\R)}.\]
	Since both the numerator and the denominator are finite sums of the form
	$\sum_{k=0}^{m}a^{k-1}c_k$, the common factor $a^{-1}$ cancels in the ratio, and letting $a\to \infty$ picks out the $k=m$ term in each sum. This, together with \eqref{eq:real-mth-derivative-approximation}, \eqref{eq:Hausdorff-real-mth-derivative-approximation}, and \eqref{eq:Hausdorff-error-mth-derivative}, implies that
	\begin{align*}
		0&\leq \frac{\left\|\mathscr H_{\varphi_\delta}\big( D_a(F_{\varepsilon,\sigma}^*)\big) - D_a(F_{\varepsilon,\sigma}^*)\int_{0}^{\infty} t^{-m}\,\varphi_\delta(t)\,dt\right\|_{H^1_m(\R)}}{\left\|D_a(F_{\varepsilon,\sigma}^*)\right\|_{H^1_m(\R)}}\\
		&\xrightarrow{a\to \infty} \frac{\left\|\int_{0}^{\infty} \frac{t^{-m}\varphi_\delta(t)}{t}\, (F_{\varepsilon,\sigma}^*)^{(m)}\left(\frac{\cdot}{t}\right)\,dt - (F_{\varepsilon,\sigma}^*)^{(m)}\int_{0}^{\infty} t^{-m}\,\varphi_\delta(t)\,dt\right\|_{H^1(\R)}}{\|(F_{\varepsilon,\sigma}^*)^{(m)}\|_{H^1(\R)}}\\
		&\xrightarrow{\sigma\to 0} \frac{\left\|\int_{0}^{\infty} \frac{t^{-m}\varphi_\delta(t)}{t} f_\varepsilon^*\left(\frac{\cdot}{t}\right)\,dt - f_\varepsilon^*\int_{0}^{\infty} t^{-m}\,\varphi_\delta(t)\,dt\right\|_{H^1(\R)}}{\|f_\varepsilon^*\|_{H^1(\R)}}\\
		&\lesssim \frac{\left\|\int_{0}^{\infty} \frac{t^{-m}\varphi_\delta(t)}{t}\, f_\varepsilon^*\left(\frac{\cdot}{t}\right)\,dt - f_\varepsilon^*\int_{0}^{\infty} t^{-m}\,\varphi_\delta(t)\,dt\right\|_{L^1(\R)}}{\|f_\varepsilon^*\|_{L^1(\R)}}\\
		&\leq \int_\delta^{1/\delta} t^{-m}|\varphi(t)| \,dt\frac{\int_{\R} \left(\frac{\varepsilon \delta^{-3}}{|x + i|^{1 + \varepsilon}} + \frac{2\delta^{-5}}{|x + i|^{2}}\right)dx}{\int_{\R} \frac{1}{|x + i|^{1 + \varepsilon}}dx}\xrightarrow{\varepsilon\to 0} 0,
	\end{align*}
	where the estimate $\lesssim$ follows from Remark~\ref{re:boundary-values} and \cite[Theorem~1.1]{HKQ20}, with an implicit constant independent of $\varepsilon$ and $\delta$. Therefore, a standard functional-analytic argument yields
	\[\left|\int_{\delta}^{1/\delta} t^{-m}\varphi(t)\,dt\right|=\left|\int_{0}^{\infty} t^{-m}\varphi_\delta(t)\,dt\right|\leq \|\mathscr H_{\varphi_\delta}\|_{H_m^1(\R)\to H_m^1(\R)}.\]
	Combining this with \eqref{eq:Hausdorff-truncation-estimate} and $\max_{k\in\{0,m\}} \int_{0}^{\infty} t^{-k} |\varphi(t)|\,dt<\infty$, we obtain
	\begin{align*}
		\|\mathscr H_{\varphi}\|_{H_m^1(\R)\to H_m^1(\R)}&\geq \|\mathscr H_{\varphi_\delta}\|_{H_m^1(\R)\to H_m^1(\R)} - \|\mathscr H_\varphi -\mathscr H_{\varphi_\delta}\|_{H_m^1(\R)\to H_m^1(\R)}\nonumber\\
		&\geq \left|\int_{0}^{\infty} t^{-m}\varphi(t)\,dt\right| - 2 \max_{k\in\{0, m\}}
		\left(
		\int_0^\delta t^{-k}|\varphi(t)|\,dt
		+
		\int_{1/\delta}^\infty t^{-k}|\varphi(t)|\,dt
		\right)\\
		&\xrightarrow{\delta\to 0} \left|\int_{0}^{\infty} t^{-m}\varphi(t)\,dt\right|.
	\end{align*}	
	This, together with \eqref{eq:lower-bound-k=0}, proves
	\eqref{eq:operator-norm-lower-bound} and completes the proof of
	Theorem~\ref{thm:main}\eqref{thm:main-1}.

\eqref{thm:main-2} Define
\[F(z):=\frac{i}{(z+i)^2},\qquad z\in\mathbb C_+.\]
Clearly, \(F\in\H_m^1(\mathbb C_+)\). Therefore, by Remark~\ref{re:boundary-values}, its boundary value function
\[f(x):=F^*(x)=\frac{2x}{(x^2+1)^2} +i\frac{x^2-1}{(x^2+1)^2},\qquad x\in\mathbb R,\]
belongs to \(H_m^1(\mathbb R)\), and thus $\mathscr H_\varphi f\in H_m^1(\mathbb R)$ since $\mathscr H_\varphi$ is bounded on \(H_m^1(\mathbb R)\). Hence, by Tonelli's theorem and the assumption $\varphi\ge0$,
\begin{align*}
	\|\mathscr H_\varphi f\|_{H_m^1(\mathbb R)}
	\geq \|\mathscr H_\varphi f\|_{H^1(\mathbb R)}
	\gtrsim
	\|\mathscr H_\varphi f\|_{L^1(\mathbb R)}
	&\geq \int_0^\infty
	\left|\Re\big(\mathscr H_\varphi f(x)\big)\right|
	\,dx\\
	&=
	\int_0^\infty
	\int_0^\infty
	\frac{\varphi(t)}{t}\frac{2(x/t)}
	{\bigl((x/t)^2+1\bigr)^2}\,dt\,dx
	\\
	&=
	\left(
	\int_0^\infty
	\frac{2u}{(u^2+1)^2}\,du
	\right)
	\left(
	\int_0^\infty
	\varphi(t)\,dt
	\right),
\end{align*}
where the last equality follows from the change of variables $u=x/t$.
Consequently,
\begin{equation}\label{eq:real-necessary-k=0}
	\int_0^\infty
	\varphi(t)\,dt
	\lesssim
	\|\mathscr H_\varphi\|_{H_m^1(\mathbb R)\to H_m^1(\mathbb R)}
	\|f\|_{H_m^1(\mathbb R)}<\infty.
\end{equation}

By \eqref{eq:real-necessary-k=0} and the dominated convergence theorem, the function
\[\mathscr H_\varphi f(x)=\int_{0}^{\infty}\frac{\varphi(t)}{t} f\Bigl(\frac{x}{t}\Bigr)\,dt =i\int_{0}^{\infty}\frac{t\varphi(t)}{(x+it)^2}\,dt, \qquad x\neq 0,\]
is infinitely differentiable on \(\mathbb R\setminus\{0\}\). Moreover,
\begin{equation}\label{eq:real-Hphi-derivative}
	\bigl(\mathscr H_\varphi f\bigr)^{(k)}(x) =i(-1)^k(k+1)! \int_{0}^{\infty} \frac{t\varphi(t)}{(x+it)^{k+2}}\,dt,\qquad x\neq 0,\quad k\in\mathbb N_0.
\end{equation}
Since \(\mathscr H_\varphi f\in H_m^1(\mathbb R)\), its distributional derivatives of orders \(0\leq k\leq m\) belong to \(H^1(\mathbb R)\subset L^1(\mathbb R)\). On the other hand, by the locality of distributional differentiation and the smoothness of \(\mathscr H_\varphi f\) on \(\mathbb R\setminus\{0\}\), these derivatives coincide almost everywhere on \(\mathbb R\setminus\{0\}\) with the corresponding
pointwise derivatives given by \eqref{eq:real-Hphi-derivative}. Since \(\{0\}\) has Lebesgue measure zero, the latter derivatives belong to \(L^1(\mathbb R)\) and represent the distributional derivatives of \(\mathscr H_\varphi f\) on \(\mathbb R\) for every \(0\leq k\leq m\).

By \eqref{eq:real-necessary-k=0}, Fubini's theorem and the Poisson representation of \(F\), we have
\[\mathscr H_\varphi F(z) :=P_y*\bigl(\mathscr H_\varphi f\bigr)(x) =\int_0^\infty\frac{\varphi(t)}{t}F\Bigl(\frac{z}{t}\Bigr)\,dt =i\int_0^\infty\frac{t\varphi(t)}{(z+it)^2}\,dt, \qquad z=x+iy\in\mathbb C_+,\]
where
\[P_y(u)=\frac{1}{\pi}\frac{y}{u^2+y^2},\qquad u+iy\in\mathbb C_+,\]
is the Poisson kernel of the upper half-plane. Again by \eqref{eq:real-necessary-k=0} and the dominated convergence theorem, \(\mathscr H_\varphi F\) is holomorphic on \(\mathbb C_+\). Moreover, by differentiation under the integral sign and the commutation of distributional differentiation with Poisson convolution, for every \(0\leq k\leq m\),
\begin{equation}\label{eq:complex-Hphi-derivative}
	\bigl(\mathscr H_\varphi F\bigr)^{(k)}(z) = i(-1)^k(k+1)! \int_{0}^{\infty} \frac{t\varphi(t)}{(z+it)^{k+2}}\,dt = P_y*\left(\bigl(\mathscr H_\varphi f\bigr)^{(k)}\right)(x).
\end{equation}

By \eqref{eq:complex-Hphi-derivative} and \cite[Theorem 11.2]{Du}, since
$\mathscr H_\varphi f\in H_m^1(\mathbb R)$, we obtain \(\mathscr H_\varphi F\in\H_m^1(\mathbb C_+)\). Therefore, by Lemma~\ref{lem:hardy-boundary-integral}, \eqref{eq:complex-Hphi-derivative}, Tonelli's theorem and the assumption \(\varphi\ge 0\),
\begin{align*}
	\frac12
	\bigl\|(\mathscr H_\varphi F)^{(m)}\bigr\|_{\H^1(\mathbb C_+)}
	&\ge
	\int_0^\infty
	\left|(\mathscr H_\varphi F)^{(m)}(iy)\right|
	\,dy
	\\
	&=
	(m+1)!
	\int_0^\infty
	\int_0^\infty
	\frac{t\varphi(t)}
	{(y+t)^{m+2}}
	\,dt\,dy
	\\
	&=
	(m+1)!
	\left(
	\int_0^\infty
	\frac{du}{(u+1)^{m+2}}
	\right)
	\left(
	\int_0^\infty
	\frac{\varphi(t)}{t^m}\,dt
	\right),
\end{align*}
where the last equality follows from the change of variables $u=y/t$.
Consequently,
\[\int_0^\infty \frac{\varphi(t)}{t^m}\,dt \le \frac{1}{2m!} \bigl\|(\mathscr H_\varphi F)^{(m)}\bigr\|_{\H^1(\mathbb C_+)} <\infty.\]
By \eqref{eq:real-necessary-k=0}, it follows that \eqref{Bm1} holds. Moreover, by part \eqref{thm:main-1},
\[\|\mathscr H_\varphi\|_{H_m^1(\mathbb R)\to H_m^1(\mathbb R)}
=
\max_{k\in\{0,m\}} \int_0^\infty t^{-k}\varphi(t)\,dt.\]
This completes the proof of	Theorem~\ref{thm:main}\eqref{thm:main-2}.

\end{proof}

\begin{remark}\label{re:norm-independent-lower-bound}
	The proof of the lower bound \eqref{eq:operator-norm-lower-bound}
	does not rely on the particular norm used on $H^1(\mathbb R)$. Consequently, if $\|\cdot\|_0$ is any norm on $H^1(\mathbb R)$ equivalent to the norm $\|\cdot\|_{H^1(\R)}$ used here, and $H_m^1(\mathbb R)$ is equipped with the induced norm
	\[
	\|f\|_m:=\sum_{k=0}^m \|f^{(k)}\|_0,
	\]
	then
	\[
	\max_{k\in\{0,m\}}
	\left|
	\int_0^\infty t^{-k}\varphi(t)\,dt
	\right|
	\le
	\|\mathscr H_\varphi\|_
	{(H_m^1(\mathbb R),\|\cdot\|_m)
		\to
		(H_m^1(\mathbb R),\|\cdot\|_m)}.
	\]
\end{remark}

%
%

\end{document}